\documentclass[runningheads]{llncs}
\usepackage[T1]{fontenc}
\usepackage{newtxtext}       % 
\usepackage[varvw]{newtxmath}       % selects Times Roman as basic font
\usepackage{subcaption}
\usepackage{booktabs}
\usepackage{graphicx}

\usepackage{amsmath,amsfonts}

\usepackage{array,multirow}
\usepackage{adjustbox}

\usepackage{xcolor}
\usepackage{tikz}
\usepackage{pgfplots}
\usepackage{pgfplotstable}
\usetikzlibrary{arrows}
\usepgfplotslibrary{statistics}
\usepgfplotslibrary{groupplots}
\pgfplotsset{compat=1.18}

\pgfplotsset{
    compat=1.18,
    label style={font=\footnotesize},
    tick label style={font=\scriptsize}
}

\definecolor{MIPColor}{HTML}{003A7D}
\definecolor{CPColor}{HTML}{FF9D3A}
\definecolor{LPColor}{HTML}{4ECB8D}
\definecolor{SColor}{HTML}{D83034}
\definecolor{RColor}{HTML}{FF73B6}
\definecolor{SRColor}{HTML}{C701FF}
\definecolor{EColor}{HTML}{008DFF}

\usepackage[numbers,square]{natbib}
\usepackage{hyperref}
\hypersetup{hidelinks}
\usepackage{dirtytalk}

\definecolor{EVblue}{rgb}{0.19, 0.55, 0.91}
\definecolor{EVgreen}{rgb}{0.4, 0.69, 0.2}
\definecolor{RYB2}{rgb}{0.19, 0.55, 0.91}
\definecolor{RYB3}{rgb}{0.4, 0.69, 0.2}
\definecolor{RYB4}{rgb}{1.0, 0.75, 0.0}

\newcommand{\G}{\mathcal{G}}
\newcommand{\V}{\mathcal{V}}
\newcommand{\A}{\mathcal{A}}
\newcommand{\R}{\mathcal{R}}
\newcommand{\T}{\mathcal{T}}
\newcommand{\W}{\mathcal{W}}

\makeatletter
\newenvironment{mysubequations}[1]
 {%
   \addtocounter{equation}{-1}%
   \begin{subequations}
   \renewcommand{\theparentequation}{#1-}%
   \def\@currentlabel{#1}%
 }
 {%
   \end{subequations}\ignorespacesafterend
 }
\makeatother
\allowdisplaybreaks

\begin{document}
\title{Arc-Flow-Based Cost Propagation in Constraint Programming for Electric Vehicle Charging Scheduling}

\titlerunning{Arc-Flow Cost Propagation in CP for EV Charging}
\author{Daniel Yam\'in \and Willem-Jan van Hoeve}
%\thanks{\href{dyamin@andrew.cmu.edu}{dyamin@andrew.cmu.edu}} \and Willem-Jan van Hoeve}

\authorrunning{D. Yam\'in and W.-J. van Hoeve}

\institute{
Tepper School of Business, Carnegie Mellon University,
Pittsburgh, PA, USA\\
\email{\{dyamin,vanhoeve\}@andrew.cmu.edu}
}
\maketitle              % typeset the header of the contribution
\begin{abstract}
% The abstract should briefly summarize the contents of the paper in
Electric vehicle (EV) charging scheduling has become increasingly important, with exact solution methods predominantly relying on mixed-integer programming (MIP). Constraint programming (CP) has received less attention in this domain, despite its strengths in scheduling. We develop a CP formulation based on interval variables and cumulative resource functions for an EV charging scheduling problem with charger and grid capacity constraints, adjustable charging power, and time-dependent electricity tariffs. We compare it with a recent arc-flow MIP formulation, strengthening both with valid inequalities and lower bounds. To enhance CP, we use a Lagrangian relaxation of the arc-flow formulation and exploit linear programming (LP) dual information to derive additional constraints that enable reduced-cost propagation in CP without introducing arc-flow variables or requiring dedicated propagators. We compare this compact approach with one that explicitly embeds the arc-flow network in CP. Computational experiments show that standalone CP performs well under makespan minimization but struggles to prove optimality under cost minimization. In this setting, compact propagation is more effective than embedded propagation and yields substantial gains beyond those of the initial arc-flow LP bound, allowing CP to outperform arc-flow MIP on most instances, although the latter solves more instances overall.

\end{abstract}

\section{Introduction}

Electric vehicles (EVs) are increasingly being adopted in urban logistics and transportation operations, generating growing interest in the associated optimization problems. Among these, the EV charging scheduling problem (E-VCSP) has attracted significant attention due to its practical relevance and computational complexity. Several challenges arise in this context: charging infrastructure remains limited~\citep{yamin2025electric}, battery charging follows nonlinear functions~\citep{montoya2017electric}, and charging operations may need to be non-preemptive~\citep{dolgui2025scheduling}. In addition, growing electricity demand has made power distribution capacity a major bottleneck~\citep{hartvigsson2022large}. To ensure reliability, energy providers impose time-of-use (TOU) electricity tariffs, facility-related demand (FRD) charges, and grid power limits~\citep{pelletier2018charge}. In response, EV operators increasingly rely on \emph{active charging management systems}, which dynamically adjust charging power to meet grid constraints and enable \emph{peak shaving}~\citep{he2020optimal}.

EV charging scheduling can be studied either as an independent problem for a given set of EV routes~\citep{pelletier2018charge,abdelwahed2020evaluating} or jointly with other decisions, such as vehicle assignment~\citep{wu2022multi,azema2024constraint} and routing~\citep{lam2022,yamin2025electric,yamin2026branchpricecut}. Most exact solution methods for these problems rely on mixed-integer (linear) programming (MIP) models or tailored branch-price-and-cut algorithms~\citep{perumal2022electric,dolgui2025scheduling}. These approaches typically exploit an underlying network structure through arc-flow or path-based formulations, which can yield stronger linear programming (LP) bounds than traditional MIP formulations in the original variable space~\citep{yamin2026dantzig}. On the other hand, only a few studies have explored constraint programming (CP) for EV charging scheduling, either as a standalone approach or within integrated methods~\citep{azema2024constraint,lam2022,booth2019constraint}. This is somewhat surprising, given the well-known advantages of CP over MIP in certain classes of scheduling problems~\citep{laborie2018ibm,naderi2023mixed}.

% In other applications, integrating CP with network-based formulations has been shown to enhance cost-based propagation~\citep{demassey2006cost,bergman2015lagrangian,bergman2015improved}. These approaches typically rely on dedicated propagators and maintain explicit network representations during CP search. 
% In this work, we similarly study how the arc-flow bound from MIP can be integrated into CP for cost propagation. Specifically, we expresses arc-flow reduced-cost information through an aggregate constraint over the existing CP variables. Our approach uses only built-in propagators and no explicit network during search.

We study an EV charging scheduling problem, denoted E-VCSP-CGC, with charger and grid capacity constraints, adjustable charging power, and time-dependent electricity tariffs. We consider two objectives: minimizing total charging costs, including TOU tariffs and FRD charges, and minimizing makespan, reflecting cost- and time-sensitive operations, respectively. Our contributions are the following:
\begin{itemize}\setlength{\itemsep}{0pt}\setlength{\parskip}{0pt}
    \item[(i)] We develop a CP formulation based on interval variables and cumulative resource functions to model non-preemptive charging with adjustable power. We also derive valid inequalities and lower bounds to strengthen both this formulation and a recent arc-flow MIP formulation~\citep{yamin2026branchpricecut}.

    \item[(ii)] We use a Lagrangian relaxation of the arc-flow formulation and LP dual information to derive an aggregate cost-bounding constraint over the existing CP variables. This constraint combines reduced-cost contributions from the slacks of the dualized constraints and individual charging paths, enabling propagation using only built-in propagators and without an explicit network during search. We also consider an approach that explicitly embeds the arc-flow network in CP.

    %\item[(ii)] We use a Lagrangian relaxation of the arc-flow formulation and exploit LP dual information to derive additional CP constraints based on the slacks of the dualized constraints and the modified costs of individual charging paths. These constraints enable reduced-cost propagation without introducing arc-flow variables or requiring dedicated propagators. We also consider an approach that explicitly embeds the arc-flow network in CP.

    \item[(iii)] We conduct a computational study comparing arc-flow MIP and CP and assessing the proposed cost-propagation strategies. Our results show that standalone CP performs well under makespan minimization but struggles to prove optimality under cost minimization. In this setting, compact propagation is more effective than embedded propagation and yields substantial gains beyond those of the initial arc-flow LP bound, allowing CP to outperform arc-flow MIP on most instances, although the latter solves more instances overall.
\end{itemize}

% The remainder of this paper is organized as follows. Section~\ref{s_relatedWork} reviews related work. Section~\ref{s_definition} formally defines the E-VCSP-CGC. Section~\ref{s_mathFormulations} presents the arc-flow MIP and CP formulations. Section~\ref{s_integrated} introduces arc-flow-based reduced-cost propagation. Section~\ref{s_results} reports the computational results. Finally, Section~\ref{s_conclusion} concludes the paper.

\section{Related Work} \label{s_relatedWork}

Previous studies on EV charging scheduling have considered various operational constraints, including piecewise-linear recharging, time-dependent electricity costs, and grid capacity, primarily using MIP formulations and decomposition methods~\citep{pelletier2018charge,abdelwahed2020evaluating,wu2022multi}. Related studies jointly optimize vehicle routing and charging, with charging taking place either at the depot~\citep{yamin2025electric,yamin2026branchpricecut} or \emph{en route}~\citep{lam2022,desaulniers2016exact}. In particular, \citet{yamin2026branchpricecut} incorporate adjustable charging power and grid capacity within a branch-price-cut-and-check framework. We adopt their charging model and time--power network for the charging scheduling subproblem and extend the resulting arc-flow formulation to accommodate cost and makespan minimization.

CP has received less attention in EV applications. \citet{azema2024constraint} develop a CP formulation for electric bus assignment and charging scheduling with parking constraints, reporting computational benefits over MIP-based approaches. \citet{lam2022} use CP to verify charging feasibility within a decomposition method for EV routing. More closely related to our work, \citet{booth2019constraint} compare CP and MIP formulations for EV routing and propose a hybrid approach that uses MIP solutions to initialize CP search. Their results demonstrate the potential of integrating both approaches in an EV context. 

A related line of research concerns the use of optimization techniques for \emph{optimality reasoning} in CP, both to tighten objective bounds and to eliminate variable values that cannot lead to improving solutions (i.e., cost-based filtering). Such techniques exploit LP and Lagrangian duality, including reduced costs and information from dual multipliers~\citep{focacci1999cost,hooker2006operations,berthiaume2026theory}. Reduced-cost information can also be aggregated into constraints involving both decision and slack variables~\citep{oliva2001constraint,bartlett2005temporal}. For network-based relaxations, shortest-path calculations enable efficient cost-based filtering, as illustrated by the cost-regular constraint and decision diagram relaxations~\citep{demassey2006cost,bergman2015lagrangian,bergman2015improved}. 
Alternatively, network-based propagation can be implemented through a decomposition into primitive constraints, as shown for weighted grammar constraints~\citep{KatsirelosNW08,KatsirelosNW11}.
Our compact approach exploits reduced-cost information from an arc-flow LP relaxation through additional constraints in an interval-based CP formulation, without requiring dedicated propagators or maintaining the network during search.

\section{Problem Definition} \label{s_definition}

The electric vehicle charging scheduling problem with charger and grid capacity constraints (E-VCSP-CGC) is defined over a discrete set of time periods $\T:=\{1,\ldots,\overline{T}\}$, each of duration $\tau>0$. Period $t\in\T$ corresponds to the semi-open interval $[(t-1)\tau,t\cdot\tau)$, and charging decisions are made at the beginning of each period.

We consider a single charging station equipped with $B$ identical chargers. Each charger can operate at a power level selected from a discrete set $\W = \{w_1, \ldots, w_L\}$, where $0 < w_1 < \cdots < w_L$. The charging station has a grid power limit $W$. Charging incurs a per-unit energy cost $c_t \geq 0$ in each period $t\in\T$ and an FRD charge $F \geq 0$ per unit of peak power drawn from the grid over the planning horizon.

At the depot, a set of EV routes $\R$ requires recharging; we use \say{route} and \say{EV} interchangeably. Each route $r\in\R$ begins with zero energy, representing a minimum state of charge, and requires $E_r$ units of energy to complete its next trip. It also has earliest and latest admissible charging periods $\underline{T}_r,\overline{T}_r\in\T$, with $\underline{T}_r\leq\overline{T}_r$. We denote the corresponding charging window by $\T^r:=\{\underline{T}_r,\ldots,\overline{T}_r\}\subseteq\T$. Each EV may charge at most once, using a single charger over consecutive periods within its charging window (i.e., preemption is prohibited). During charging, the power level may be adjusted at most $N$ times for battery health considerations.

We adopt the piecewise-linear recharging functions of~\citet{montoya2017electric}. As shown in Proposition~1 of~\citet{yamin2026branchpricecut}, under these functions, satisfying the energy requirement of each route is equivalent to meeting a threshold on the total charging power assigned over time. Specifically, let $w_t^r\in\W\cup\{0\}$ denote the charging power assigned to route $r$ in period $t$, with $w_t^r=0$ when the route is not charging. Then, route $r$ reaches at least $E_r$ units of energy if and only if $\sum_{t\in\T^r}w_t^r\geq Q_r$, where $Q_r$ is a threshold determined by the recharging function and the initial and required energy levels. We use this equivalent condition to enforce the energy requirements in our formulations.

The E-VCSP-CGC consists of finding charging schedules satisfying these requirements while minimizing either total charging costs, including TOU electricity tariffs and FRD charges, or the makespan, defined as the last period in which any EV charges.

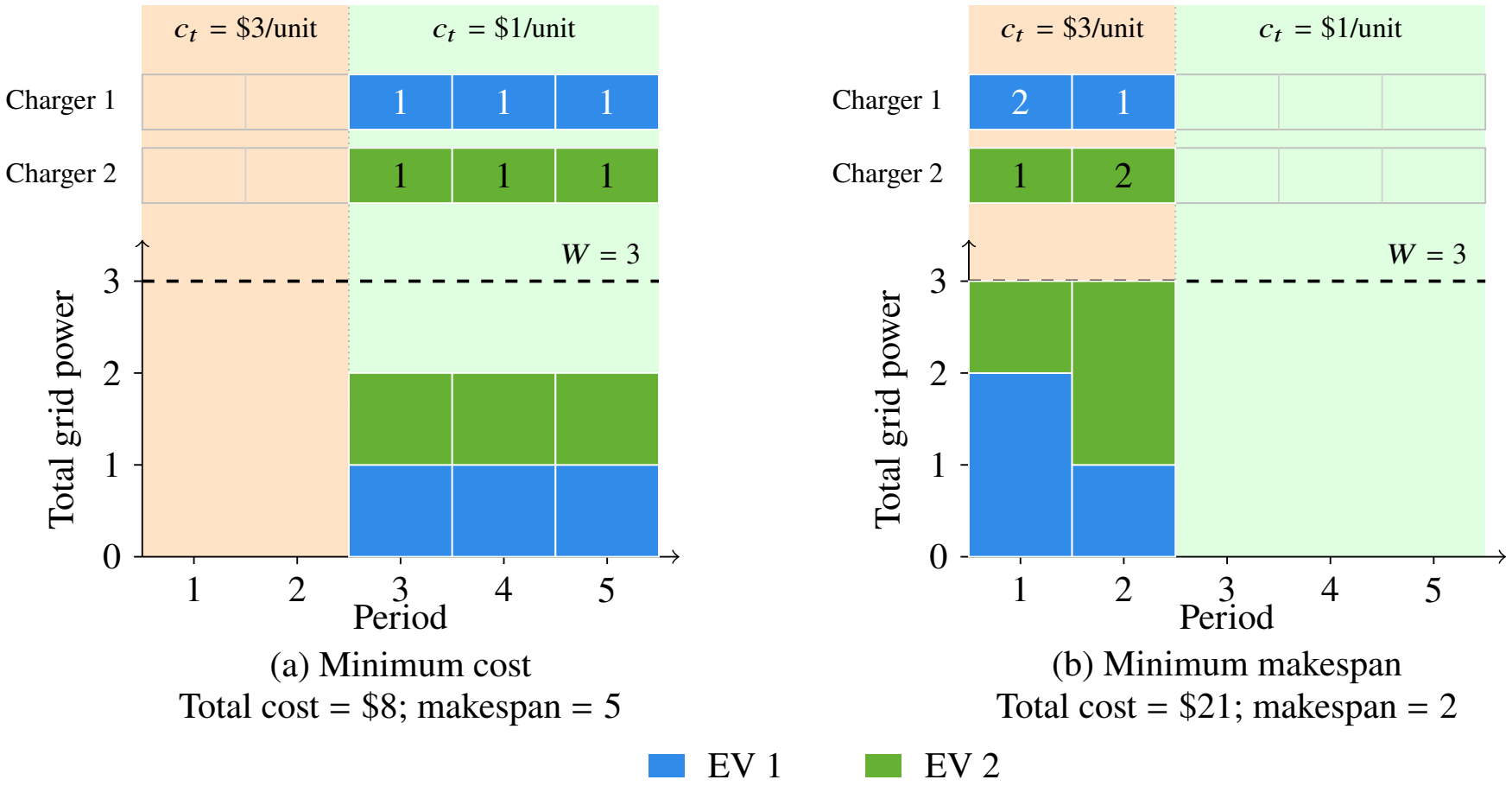
\begin{figure}[t]
\centering
\providecolor{EVblue}{RGB}{0,112,255}
\providecolor{EVgreen}{RGB}{3,192,60}
\begin{adjustbox}{max width=0.95\linewidth}
\begin{tikzpicture}[x=0.9cm,y=0.8cm,font=\footnotesize]

% ============================================================
% Common elements for both panels
% ============================================================
\foreach \offset in {0,8}{
    \begin{scope}[shift={(\offset,0)}]

        % Tariff regions
        \fill[orange!22] (0,0) rectangle (2,6);
        \fill[green!12] (2,0) rectangle (5,6);
        \draw[gray!60,densely dotted] (2,0) -- (2,6);

        \node[font=\scriptsize] at (1,5.75)
            {$c_t=\$3$/unit};
        \node[font=\scriptsize] at (3.5,5.75)
            {$c_t=\$1$/unit};

        % Charger rows
        \draw[gray!50] (0,4.65) rectangle (5,5.25);
        \draw[gray!50] (0,3.85) rectangle (5,4.45);

        \node[anchor=east,font=\scriptsize] at (-0.12,4.95)
            {Charger 1};
        \node[anchor=east,font=\scriptsize] at (-0.12,4.15)
            {Charger 2};

        % Period divisions in charger rows
        \foreach \t in {1,...,4}{
            \draw[gray!35] (\t,4.65) -- (\t,5.25);
            \draw[gray!35] (\t,3.85) -- (\t,4.45);
        }

        % Grid capacity
        \draw[dashed,thick] (0,3) -- (5,3);
        \node[anchor=south east,font=\scriptsize]
            at (4.95,3.05) {$W=3$};

        % Axes for total grid demand
        \draw[->] (0,0) -- (5.2,0);
        \draw[->] (0,0) -- (0,3.45);

        \foreach \y in {0,1,2,3}{
            \draw (0,\y) -- (-0.08,\y);
            \node[left] at (-0.08,\y) {$\y$};
        }

        \foreach \t in {1,...,5}{
            \draw ({\t-0.5},0) -- ({\t-0.5},-0.08);
            \node[below] at ({\t-0.5},-0.08) {$\t$};
        }

        \node at (2.5,-0.65) {Period};
        \node[rotate=90] at (-0.75,1.6) {Total grid power};

    \end{scope}
}

% ============================================================
% Panel (a): minimum cost
% ============================================================
\begin{scope}

    \foreach \x in {2,3,4}{
        % Charger 1: EV 1 at power 1
        \filldraw[fill=EVblue,draw=white]
            (\x,4.65) rectangle ({\x+1},5.25);
        \node[text=white] at ({\x+0.5},4.95) {$1$};

        % Charger 2: EV 2 at power 1
        \filldraw[fill=EVgreen,draw=white]
            (\x,3.85) rectangle ({\x+1},4.45);
        \node at ({\x+0.5},4.15) {$1$};

        % Total grid demand, stacked by EV
        \filldraw[fill=EVblue,draw=white]
            (\x,0) rectangle ({\x+1},1);
        \filldraw[fill=EVgreen,draw=white]
            (\x,1) rectangle ({\x+1},2);
    }

    \node[font=\small] at (2.5,-1.2)
        {(a) Minimum cost};
    \node at (2.5,-1.65)
        {Total cost $=\$8$; makespan $=5$};

\end{scope}

% ============================================================
% Panel (b): minimum makespan
% ============================================================
\begin{scope}[shift={(8,0)}]

    % Charger 1: EV 1 at powers 2 and 1
    \filldraw[fill=EVblue,draw=white]
        (0,4.65) rectangle (1,5.25);
    \filldraw[fill=EVblue,draw=white]
        (1,4.65) rectangle (2,5.25);
    \node[text=white] at (0.5,4.95) {$2$};
    \node[text=white] at (1.5,4.95) {$1$};

    % Charger 2: EV 2 at powers 1 and 2
    \filldraw[fill=EVgreen,draw=white]
        (0,3.85) rectangle (1,4.45);
    \filldraw[fill=EVgreen,draw=white]
        (1,3.85) rectangle (2,4.45);
    \node at (0.5,4.15) {$1$};
    \node at (1.5,4.15) {$2$};

    % Total grid demand, stacked by EV
    \filldraw[fill=EVblue,draw=white]
        (0,0) rectangle (1,2);
    \filldraw[fill=EVblue,draw=white]
        (1,0) rectangle (2,1);

    \filldraw[fill=EVgreen,draw=white]
        (0,2) rectangle (1,3);
    \filldraw[fill=EVgreen,draw=white]
        (1,1) rectangle (2,3);

    \node[font=\small] at (2.5,-1.2)
        {(b) Minimum makespan};
    \node at (2.5,-1.65)
        {Total cost $=\$21$; makespan $=2$};

\end{scope}

% ============================================================
% Shared legend
% ============================================================
\fill[EVblue] (4.9,-2.4) rectangle (5.25,-2.15);
\node[anchor=west] at (5.35,-2.275) {EV~1};

\fill[EVgreen] (7,-2.4) rectangle (7.35,-2.15);
\node[anchor=west] at (7.45,-2.275) {EV~2};

\end{tikzpicture}
\end{adjustbox}
\caption{Minimum-cost and minimum-makespan charging schedules.}
\label{f_example}
\end{figure}

\paragraph{Illustrative Example}
Consider an instance with $|\R|=2$ EVs, $B=2$ chargers, available powers $\W=\{1,2\}$, grid capacity $W=3$, and at most $N=1$ power adjustment per EV. Both EVs are available throughout five periods of duration $\tau=1$, with $Q_1=Q_2=3$. The electricity tariffs are $c_1=c_2=3$ and $c_3=c_4=c_5=1$, and the FRD charge is $F=1$. Figure~\ref{f_example} illustrates the tradeoff between
minimizing cost and makespan.

\section{Mathematical Formulations} \label{s_mathFormulations}

% We present mathematical formulations for the E-VCSP-CGC. Section~\ref{ss_MIP} introduces an arc-flow-based MIP formulation, Section~\ref{ss_CP} presents a CP formulation, and Section~\ref{ss_strengthening} derives valid inequalities and lower bounds to strengthen both formulations.

\subsection{Arc-Flow Mixed-Integer Programming Formulation} \label{ss_MIP}

The arc-flow MIP formulation extends the one in~\citet{yamin2026branchpricecut}. It is based on a time--power expanded network $\G = (\V, \A)$. The vertex set is $\V := \{o\} \cup (\T \times \W) \cup \{d\}$, where $o$ is the source vertex, each pair $(t,w) \in (\T \times \W)$ represents a period-power combination, and $d$ is the sink vertex. The arc set is $\A:=\A_1\cup\A_2\cup\A_3\cup\A_4$, where
\begin{itemize}\setlength{\itemsep}{0pt}\setlength{\parskip}{0pt}
    \item $\A_1:=\{((t,w), d)\mid (t,w)\in\T\times\W\}$ represents charging end times,
    \item $\A_2:=\{((t,w),(t+1,w))\mid (t,w)\in\T\times\W,\ t<\overline{T}\}$ represents one-period charging without power adjustment in the following period,
    \item $\A_3:=\{((t,w),(t+1,w'))\mid (t,w)\in\T\times\W,\ t<\overline{T},\ w'\in\W,\ w\neq w'\}$ represents one-period charging with a power adjustment in the following period, and
    \item $\A_4:=\{(o,(t,w))\mid (t,w)\in\T\times\W\}$ represents charging start times.
\end{itemize}

\begin{figure}[t]
\centering
\begin{tikzpicture}[
    scale=0.75,
    transform shape,
    x=1.65cm,
    y=1cm,
    >=stealth,
    font=\footnotesize,
    state/.style={
        circle,draw,fill=white,
        minimum size=8mm,inner sep=1pt
    },
    terminal/.style={
        circle,draw,fill=gray!15,
        minimum size=7mm,inner sep=1pt
    },
    startend/.style={->,dashed,gray!60,thin},
    samepower/.style={->,gray!70,thick},
    switchpower/.style={->,gray!70,densely dotted,thick}
]

% Source and sink
\node[terminal] (o) at (0,0) {$o$};
\node[terminal] (d) at (6,0) {$d$};

% Period-power vertices
\foreach \t in {1,...,5}{
    \node[state] (v\t1) at (\t,0.75) {$(\t,1)$};
    \node[state] (v\t2) at (\t,-0.75) {$(\t,2)$};
}

% Straight start arcs to the first period
\draw[startend] (o.east) -- (v11.west);
\draw[startend] (o.east) -- (v12.west);

% Curved start arcs
\foreach \t in {2,...,5}{
    \pgfmathsetmacro{\height}{1.35+0.23*\t}
    \draw[startend]
        (o.north)
        .. controls (0,\height) and (\t,\height) ..
        (v\t1.north);
    \draw[startend]
        (o.south)
        .. controls (0,-\height) and (\t,-\height) ..
        (v\t2.south);
}

% Straight end arcs from the last period
\draw[startend] (v51.east) -- (d.west);
\draw[startend] (v52.east) -- (d.west);

% Curved end arcs
\foreach \t in {1,...,4}{
    \pgfmathsetmacro{\height}{1.35+0.23*(6-\t)}
    \draw[startend]
        (v\t1.north east)
        .. controls (\t,\height) and (6,\height) ..
        (d.north);
    \draw[startend]
        (v\t2.south east)
        .. controls (\t,-\height) and (6,-\height) ..
        (d.south);
}

% Consecutive-period arcs
\foreach \t/\next in {1/2,2/3,3/4,4/5}{
    \draw[samepower] (v\t1) -- (v\next1);
    \draw[samepower] (v\t2) -- (v\next2);
    \draw[switchpower] (v\t1) -- (v\next2);
    \draw[switchpower] (v\t2) -- (v\next1);
}

% EV 1: o -> (1,2) -> (2,1) -> d
\draw[startend,draw=EVblue,line width=1.1pt]
    (o.east) -- (v12.west);

\draw[switchpower,draw=EVblue,line width=1.1pt]
    (v12) -- (v21);

\draw[startend,draw=EVblue,line width=1.1pt]
    (v21.north east)
    .. controls (2,2.27) and (6,2.27) ..
    (d.north);

% EV 2: o -> (1,1) -> (2,2) -> d
\draw[startend,draw=EVgreen,line width=1.1pt]
    (o.east) -- (v11.west);

\draw[switchpower,draw=EVgreen,line width=1.1pt]
    (v11) -- (v22);

\draw[startend,draw=EVgreen,line width=1.1pt]
    (v22.south east)
    .. controls (2,-2.27) and (6,-2.27) ..
    (d.south);

% Legend
\begin{scope}[x=1cm,y=1cm,shift={(0,-2.45)}]
    \draw[startend,draw=black]
        (0,0) -- (0.6,0);
    \node[anchor=west] at (0.55,0)
        {$\A_1\cup\A_4$: start/end};

    \draw[samepower,draw=black]
        (3.85,0) -- (4.45,0);
    \node[anchor=west] at (4.4,0)
        {$\A_2$: same power};

    \draw[switchpower,draw=black]
        (7.2,0) -- (7.8,0);
    \node[anchor=west] at (7.75,0)
        {$\A_3$: adjustment};

    % Second row: EV paths
    \fill[EVblue]
        (2.6,-0.55) rectangle (2.95,-0.35);
    \node[anchor=west] at (3.1,-0.45)
        {EV 1};

    \fill[EVgreen]
        (5.6,-0.55) rectangle (5.95,-0.35);
    \node[anchor=west] at (6.1,-0.45)
        {EV 2};
\end{scope}

\end{tikzpicture}
\caption{Time--power expanded network for the example in
Figure~\ref{f_example}.}
\label{f_chargingscheduling}
\end{figure}
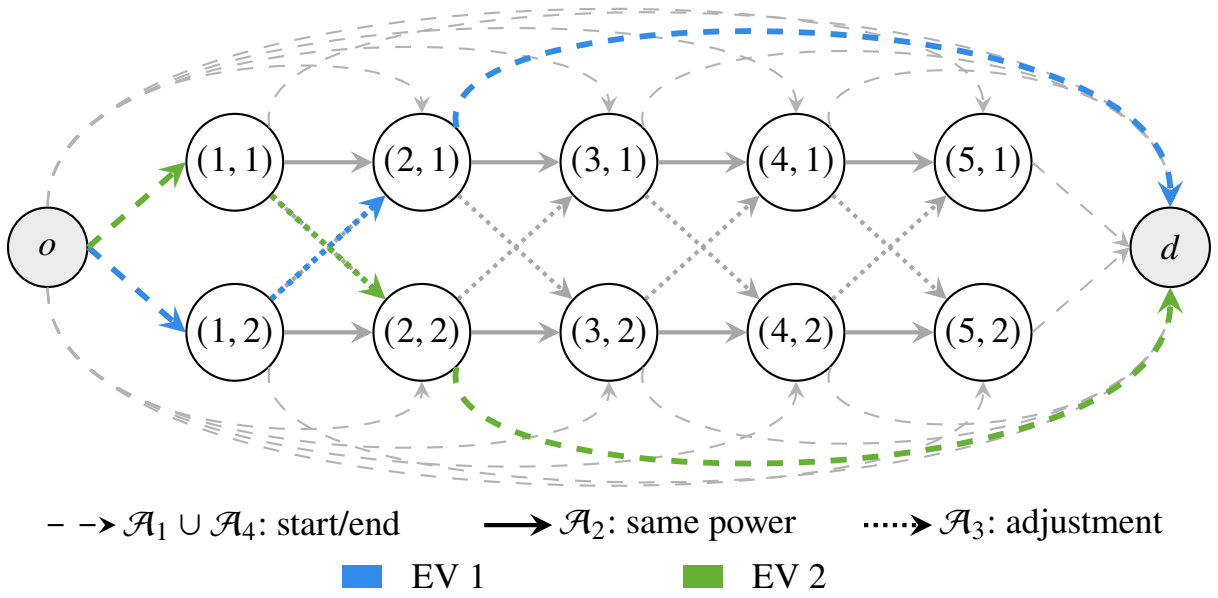

Any feasible charging schedule for route set $\R$ can be mapped to an $o$-to-$d$ flow of value $|\R|$ in $\G$. Moreover, for each route $r \in \R$, we define its subgraph $\G^{r} = (\V^{r}, \A^{r})$ induced by the subset of vertices $\V^{r} := \{o\} \cup (\T^{r} \times \W) \cup \{d\} \subseteq \V$. Accordingly, $\A^{r} := \{(i,j) \in \A \mid i,j \in \V^{r}\}$. Figure~\ref{f_chargingscheduling} illustrates this construction for the example in Figure~\ref{f_example}, with the colored paths mapping to the minimum-makespan schedule. 

For each route $r\in\R$, let $y^r_{a}\in\{0,1\}$ indicate whether arc $a=(i,j)\in\A^r$ is selected, and $x^r_{t\ell}\in\{0,1\}$ indicate whether $r$ charges in period $t\in\T^r$ at power $w_\ell\in\W$. Let $\Delta\geq0$ be the peak grid power, and define $\delta^+_r(i):=\{a =(i,j) \in \A^r\}$ and $\delta^-_r(i):=\{a=(j,i) \in \A^r\}$. The min-cost E-VCSP-CGC is formulated as follows:
{\small
\begin{mysubequations}{MIP}
\label{eq_MIP}
\begin{align}
    \min \quad
    & \tau\sum_{r\in\R}\sum_{t\in\T^r}\sum_{\ell=1}^{L}
      c_t w_\ell x^r_{t\ell}+F\cdot \Delta
    \label{eq_MIP_objective}\\
    \text{s.t.}\quad
    & \sum_{a\in\delta_r^+(o)}y^r_a=1
    && \forall r\in\R,
    \label{eq_MIP_partitioning}\\
    & \sum_{a\in\delta_r^+(i)}y^r_{a}
      -\sum_{a\in\delta_r^-(i)}y^r_{a}=0
    && \forall i\in\T^r\times\W,\ r\in\R,
    \label{eq_MIP_conservation}\\
    & x^r_{t\ell}
      =\sum_{a\in\delta_r^+((t,w_\ell))}
      y^r_{a}
    && \forall r\in\R,\ t\in\T^r,\ \ell=1,\ldots,L,
    \label{eq_MIP_linking}\\
    & \sum_{r\in\R\,:\,t\in\T^r}
      \sum_{\ell=1}^{L}x^r_{t\ell}\leq B
    && \forall t\in\T,
    \label{eq_MIP_chargingLimit}\\
    & \sum_{r\in\R\,:\,t\in\T^r}
      \sum_{\ell=1}^{L}w_\ell \ x^r_{t\ell}\leq W
    && \forall t\in\T,
    \label{eq_MIP_power}\\
    & \sum_{t\in\T^r}\sum_{\ell=1}^{L}
      w_\ell \ x^r_{t\ell}\geq Q_r
    && \forall r\in\R,
    \label{eq_MIP_suffPower}\\
    & \sum_{a \in\A^r\cap\A_3}y^r_{a}\leq N
    && \forall r\in\R,
    \label{eq_MIP_maxAdjust}\\
    & \sum_{r\in\R\,:\,t\in\T^r}
      \sum_{\ell=1}^{L}w_\ell \ x^r_{t\ell}\leq\Delta
    && \forall t\in\T,
    \label{eq_MIP_peakPower}\\
    & y^r_{a}\in\{0,1\}
    && \forall a\in\A^r,\ r\in\R,
    \label{eq_MIP_domain}
\end{align}
\end{mysubequations}
}

Objective~\eqref{eq_MIP_objective} minimizes total charging costs, including electricity tariffs and FRD charges. Constraints~\eqref{eq_MIP_partitioning}--\eqref{eq_MIP_linking} select one charging path per route and link network arcs to charging decisions. Constraints~\eqref{eq_MIP_chargingLimit}--\eqref{eq_MIP_peakPower} enforce charger and grid capacity limits, energy requirements, power adjustments, and peak demand. Finally, Constraints~\eqref{eq_MIP_domain} define the variable domains. For makespan minimization, let $z$ denote the last period in which any EV charges. We replace~\eqref{eq_MIP_objective} with $\min\,z$ and~\eqref{eq_MIP_peakPower} with $\sum_{t\in\T^r}\sum_{\ell=1}^{L}t\,y^r_{((t,w_\ell),d)}\leq z$ for all $r\in\R$.

\subsection{Constraint Programming Formulation} \label{ss_CP}

For the CP formulation, we leverage the native scheduling constructs of IBM CP Optimizer~\citep{laborie2018ibm}. To model adjustable charging power, we introduce \emph{charging blocks}, which represent contiguous intervals during which an EV charges at a constant power level. For each route $r\in\R$, we define a mandatory interval variable $I_r$ representing its charging activity, decomposed into at most $N+1$ optional charging blocks $B_{rk}$, $k=1,\ldots,N+1$. Each block is assigned a power level through optional interval variables $J_{rk\ell}$, $\ell=1,\ldots,L$. Consecutive blocks must be contiguous, ensuring non-preemptive charging with at most $N$ power adjustments. Interval lengths represent numbers of charging periods.  As in~\eqref{eq_MIP}, we use $x^r_{t\ell}$ to indicate whether route $r$ charges in period $t$ at power level $w_\ell$. In CP, these are expressions of the interval variables:
{\small
\begin{equation}\label{eq_CP_linking}
x^r_{t\ell}:=\sum_{k=1}^{N+1}
\operatorname{overlapLength}(J_{rk\ell},t-1,t,0),
\quad \forall r\in\R,\ t\in\T^r,\ \ell=1,\ldots,L,
\end{equation}
}

\noindent where $\texttt{overlapLength}(J_{rk\ell},t-1,t,0)$ gives the length of the intersection of $J_{rk\ell}$ with $[t-1,t)$, returning zero when the interval is absent. With these definitions, the min-cost E-VCSP-CGC is formulated as follows:

{\small
\begin{mysubequations}{CP}
\label{eq_CP}
\begin{align}
\min \quad
& \tau\sum_{r\in\R}\sum_{t\in\T^r}\sum_{\ell=1}^{L}
c_t w_\ell x^r_{t\ell}+F\cdot\Delta
&& \label{eq_CP_objective}\\
\text{s.t.} \quad
& \operatorname{span}\left(I_r,\{B_{r1},\ldots,B_{r,N+1}\}\right)
&& \forall r\in\R, \label{eq_CP_span}\\
& \operatorname{alternative}\left(B_{rk},\{J_{rk1},\ldots,J_{rkL}\}\right)
&& \forall r\in\R,\; k=1,\ldots,N+1, \label{eq_CP_alt}\\
& \operatorname{presenceOf}(B_{r,k+1})
\leq \operatorname{presenceOf}(B_{rk})
&& \forall r\in\R,\; k=1,\ldots,N, \label{eq_CP_prefix}\\
& \operatorname{endAtStart}(B_{rk},B_{r,k+1})
&& \forall r\in\R,\; k=1,\ldots,N,
\label{eq_CP_cont}\\
& \operatorname{startOf}(I_r)\geq\underline{T}_r-1
&& \forall r\in\R, \label{eq_CP_release}\\
& \operatorname{endOf}(I_r)\leq\overline{T}_r
&& \forall r\in\R, \label{eq_CP_deadline}\\
& \sum_{r\in\R}\operatorname{pulse}(I_r,1)\leq B
&& \label{eq_CP_chargers}\\
& \sum_{r\in\R}\sum_{k=1}^{N+1}\sum_{\ell=1}^{L}
\operatorname{pulse}(J_{rk\ell},w_\ell)\leq W
&& \label{eq_CP_grid}\\
& \sum_{k=1}^{N+1}\sum_{\ell=1}^{L}
w_\ell\operatorname{sizeOf}(J_{rk\ell},0)\geq Q_r
&& \forall r\in\R, \label{eq_CP_energy}\\
& \sum_{r\in\R}\sum_{k=1}^{N+1}\sum_{\ell=1}^{L}
\operatorname{pulse}(J_{rk\ell},w_\ell)\leq\Delta.
&& \label{eq_CP_peakPower}
\end{align}
\end{mysubequations}
}

Objective~\eqref{eq_CP_objective} minimizes total charging costs. Constraints~\eqref{eq_CP_span}--\eqref{eq_CP_cont} define the charging blocks, assign power levels, and enforce non-preemptive charging. Constraints~\eqref{eq_CP_release}--\eqref{eq_CP_peakPower} enforce charging windows, charger and grid capacity limits, energy requirements, and peak demand. To reduce symmetry and enhance propagation, we also impose the following constraints:
{\footnotesize
\begin{subequations}\label{eq_CP_strength}
\begin{align}
& \sum_{j=k}^{k+1}\operatorname{presenceOf}(J_{rj\ell}) \leq 1,
\quad \forall r\in\R,\; k\leq N,\; \ell\leq L,
\label{eq_CP_norepeat}\\
& \operatorname{sizeOf}(B_{rk},0) \geq \operatorname{presenceOf}(B_{rk}),
\quad \forall r\in\R,\; k\leq N+1,
\label{eq_CP_size}\\
& \operatorname{sizeOf}(I_r)
= \sum_{k=1}^{N+1}\operatorname{sizeOf}(B_{rk},0)
= \sum_{k=1}^{N+1}\sum_{\ell=1}^{L}
\operatorname{sizeOf}(J_{rk\ell},0),
\quad \forall r\in\R,
\label{eq_CP_duration}\\
& \sum_{k=1}^{N+1}\sum_{\ell=1}^{L-1}
(w_L-w_\ell)\operatorname{sizeOf}(J_{rk\ell},0)
\leq w_L\operatorname{sizeOf}(I_r)-Q_r,
\quad \forall r\in\R,
\label{eq_CP_budget}\\
& \sum_{r\in\R}\Bigg(
\operatorname{pulse}(I_r,w_1)
+\sum_{k=1}^{N+1}\sum_{\ell=2}^{L}
\operatorname{pulse}(J_{rk\ell},w_\ell-w_1)
\Bigg)
\leq \min\{W,\Delta\}.
\label{eq_CP_min_grid}
\end{align}
\end{subequations}
}

Constraints~\eqref{eq_CP_norepeat} and~\eqref{eq_CP_size} forbid consecutive blocks at the same power level and exclude zero-duration blocks, respectively. Constraint~\eqref{eq_CP_duration} links activity, block, and power-level durations, while Constraint~\eqref{eq_CP_budget} limits the cumulative deficit from charging below $w_L$. Finally, Constraint~\eqref{eq_CP_min_grid} separates grid consumption into a minimum consumption of $w_1$ associated with each mandatory charging activity and the additional consumption associated with the selected power levels. For makespan minimization, we remove~\eqref{eq_CP_peakPower}, replace $\min\{W,\Delta\}$ with $W$ in~\eqref{eq_CP_min_grid}, and replace~\eqref{eq_CP_objective} with $\min\,\max_{r\in\R}\operatorname{endOf}(I_r)$.

\paragraph{Connection Between Formulations} Let $\boldsymbol{x}$ and $\boldsymbol{y}$ denote the vectors of charging and arc-flow variables in~\eqref{eq_MIP} and let $\boldsymbol{I}$, $\boldsymbol{B}$, and $\boldsymbol{J}$ denote the vectors of interval variables in~\eqref{eq_CP}. The construction of the two formulations directly yields the next proposition, which we exploit in the following sections.

\begin{proposition}\label{prop_equivalence}
For any feasible solution
$(\boldsymbol{I},\boldsymbol{B},\boldsymbol{J},\Delta)$
of~\eqref{eq_CP} augmented with~\eqref{eq_CP_norepeat}--~\eqref{eq_CP_size}, there exists a feasible solution
$(\boldsymbol{x},\boldsymbol{y},\Delta)$ of~\eqref{eq_MIP}
with the same charging decisions $\boldsymbol{x}$,
as defined in~\eqref{eq_CP_linking}, and vice versa.
Moreover, for corresponding solutions, we have
\begin{equation*}
\sum_{a\in\A^r\cap\A_3}y_a^r
=
\sum_{k=1}^{N+1}\operatorname{presenceOf}(B_{rk})-1,
\quad \forall r\in\R.
\end{equation*}
\end{proposition}

\subsection{Valid Inequalities and Lower Bounds}
\label{ss_strengthening}

\paragraph{Valid Inequalities}
We exploit the discrete charging power levels by expressing charging requirements and capacity limits in terms of power indices. Define $u:=\max_{\ell=1,\ldots,L}w_\ell/\ell$ and $v:=\min_{\ell=1,\ldots,L}w_\ell/\ell$, so that $v\cdot\ell\leq w_\ell\leq u\cdot\ell$. Exploiting the integrality of the power indices, we obtain the following bounds, with $a_r:=\lceil Q_r/u\rceil$ and $C:=\min\{B\cdot L,\lfloor W/v\rfloor\}$.

\begin{proposition}
Inequalities~\eqref{eq_point_milp} are valid for~\eqref{eq_MIP}, and inequalities~\eqref{eq_point_cp} are valid for~\eqref{eq_CP}.
{\small
\begin{subequations}
\label{eq_point}
\begin{align}
& \sum_{t\in\T^r}\sum_{\ell=1}^{L}
    \ell \, x^r_{t\ell}\geq a_r
    \quad \forall r\in\R,
&& \sum_{r\in\R:\,t\in\T^r}\sum_{\ell=1}^{L}
    \ell \, x^r_{t\ell}\leq C
    \quad \forall t\in\T,
\label{eq_point_milp}\\
& \sum_{k=1}^{N+1}\sum_{\ell=1}^{L}
    \ell\,\operatorname{sizeOf}(J_{rk\ell},0)\geq a_r
    \quad \forall r\in\R,
&& \sum_{r\in\R}\sum_{k=1}^{N+1}\sum_{\ell=1}^{L}
    \operatorname{pulse}(J_{rk\ell},\ell)\leq C.
\label{eq_point_cp}
\end{align}
\end{subequations}
}
\end{proposition}
\begin{proof}
By definition of $u$ and $v$, we have
$v\cdot\ell\leq w_\ell\leq u\cdot\ell$.
Thus, the charging requirement implies a lower bound of $Q_r/u$
on the sum of selected power indices for route $r$, while the grid
capacity implies an upper bound of $W/v$ on their sum in any period.
Rounding these bounds and observing that at most $B$ EVs can charge
simultaneously, each at an index no greater than $L$, yields
\eqref{eq_point_milp}. Inequalities~\eqref{eq_point_cp} follow from
\eqref{eq_point_milp} and~\eqref{eq_CP_linking}. \qed
\end{proof}

\paragraph{Cost Lower Bounds}
Combining the charging requirements and power-index bounds,
we obtain lower bounds of $S:=\max\{\sum_{r\in\R}Q_r,v\sum_{r\in\R}a_r\}$ on the total charging power summed over all periods and $P:=\max\{\sum_{r\in\R}Q_r/\overline{T},
v\lceil(\sum_{r\in\R}a_r)/\overline{T}\rceil\}$ on peak power. Let $c_{(1)}\leq\cdots\leq c_{(\overline{T})}$ denote the TOU tariffs sorted in nondecreasing order, and define $s_j:=\min\{W,\max\{0,S-(j-1)W\}\}$ as the power allocated to the $j$th cheapest period.

\begin{proposition}
A lower bound on the total charging cost of any feasible schedule is given by $L^{\mathrm{cost}}:=\tau\sum_{j=1}^{\overline{T}}c_{(j)}s_j+F\cdot P$.
\end{proposition}

\begin{proof}
By \eqref{eq_point}, the total sum of selected power indices
is at least $\sum_{r\in\R}a_r$. Since $w_\ell\geq v\cdot\ell$,
this bound, together with the charging requirements, yields $S$.
Similarly, averaging the charging requirements and rounding up
the average sum of power indices yields the peak-power bound $P$.
Relaxing all constraints except the minimum total charging power
$S$ and the grid capacity $W$, TOU costs are minimized by allocating
power in nondecreasing order of cost, yielding
$\tau\sum_{j=1}^{\overline{T}}c_{(j)}s_j$.
Adding the FRD cost bound $F \cdot P$ yields $L^{\mathrm{cost}}$. \qed
\end{proof}

\paragraph{Makespan Lower Bounds}
Let $D_r:=\lceil Q_r/w_L\rceil$ be a lower bound on the charging duration of route $r$ in periods. The charger capacity, grid capacity, and power-index bounds yield aggregate lower bounds of $D^{\mathrm{ch}}:=\lceil(\sum_{r\in\R}D_r)/B\rceil$, $D^{\mathrm{grid}}:=\lceil(\sum_{r\in\R}Q_r)/W\rceil$, and $D^{\mathrm{disc}}:=\lceil(\sum_{r\in\R}a_r)/C\rceil$, respectively. These definitions directly yield the following bound. 

\begin{proposition}
A lower bound on the makespan of any feasible charging schedule is given by
$L^{\mathrm{makespan}}:=
    \max\left\{
        \max_{r\in\R}D_r,\,
        D^{\mathrm{ch}},\,
        D^{\mathrm{grid}},\,
        D^{\mathrm{disc}}
    \right\}$.
\end{proposition}

\section{Arc-Flow-Based Reduced-Cost Propagation}
\label{s_integrated}

Beyond providing strong LP bounds, arc-flow formulations yield reduced-cost information that we exploit through additional CP constraints, with or without explicitly embedding the arc-flow network in CP. Both approaches rely on built-in CP propagators and are based on the Lagrangian relaxation of the arc-flow formulation described next.

\subsection{Lagrangian Relaxation}

To keep the discussion general, we rewrite the LP relaxation of~\eqref{eq_MIP} in matrix form:
\begin{subequations}\label{eq_MIP_matrix}
\begin{align}
z_L:=\min\quad
&\boldsymbol{c}^\top\boldsymbol{x}+c_0x_0
\label{eq_LP_objective}\\
\text{s.t.}\quad
&\boldsymbol{A}\boldsymbol{x}
+\boldsymbol{D}\boldsymbol{y}
+\boldsymbol{a}_0x_0\leq\boldsymbol{b},
\label{eq_LP_side}\\
&\boldsymbol{x}^r=\boldsymbol{T}^r\boldsymbol{y}^r,
\quad \forall r\in\R,
\label{eq_LP_linking}\\
&\boldsymbol{F}^r\boldsymbol{y}^r=\boldsymbol{f}^r,
\quad \forall r\in\R,
\label{eq_LP_flow}\\
&\boldsymbol{x},\boldsymbol{y}\geq\boldsymbol{0},
\quad x_0\geq0.
\label{eq_LP_domain}
\end{align}
\end{subequations}
\noindent where $\boldsymbol{x}:=(\boldsymbol{x}^r)_{r\in\R}$ and $\boldsymbol{y}:=(\boldsymbol{y}^r)_{r\in\R}$ are the vectors of charging and arc-flow variables, and $x_0$ represents either the peak grid power or the makespan. Constraints~\eqref{eq_LP_side} comprise \eqref{eq_MIP_chargingLimit}--\eqref{eq_MIP_peakPower} and the strengthening inequalities and lower bounds from~\S\ref{ss_strengthening}. Constraints~\eqref{eq_LP_linking} and~\eqref{eq_LP_flow} correspond to~\eqref{eq_MIP_linking} and~\eqref{eq_MIP_partitioning}--\eqref{eq_MIP_conservation}, respectively.

We \emph{dualize} constraints~\eqref{eq_LP_side}, so that the remaining linking and flow constraints~\eqref{eq_LP_linking}--\eqref{eq_LP_flow} define, for each route $r\in\R$, the flow polytope $\mathcal{Q}^r:=\{(\boldsymbol{x}^r,\boldsymbol{y}^r)
\geq\boldsymbol{0}:
\boldsymbol{x}^r=\boldsymbol{T}^r\boldsymbol{y}^r,\ 
\boldsymbol{F}^r\boldsymbol{y}^r=\boldsymbol{f}^r\}$,
whose extreme points correspond to $o$--$d$ paths in $\G^r$.
Let $\mathcal{Q}:=(\prod_{r\in\R}\mathcal{Q}^r)\times\mathbb{R}_+$ denote the feasible region of the Lagrangian subproblem, $f(\boldsymbol{x},x_0):=\boldsymbol{c}^\top\boldsymbol{x}+c_0x_0$
the objective function, and
$\boldsymbol{g}(\boldsymbol{x},\boldsymbol{y},x_0):=
\boldsymbol{b}-\boldsymbol{A}\boldsymbol{x}
-\boldsymbol{D}\boldsymbol{y}-\boldsymbol{a}_0x_0$
the vector of slacks associated with~\eqref{eq_LP_side}. Furthermore, let $\boldsymbol{\pi}\leq\boldsymbol{0}$ denote \emph{optimal} dual multipliers associated with~\eqref{eq_LP_side}.
We define the Lagrangian function as
\begin{equation}\label{eq_lagrangian_full}
\mathcal{L}_{\boldsymbol{\pi}}(\boldsymbol{x},\boldsymbol{y},x_0)
:=f(\boldsymbol{x},x_0)
+\boldsymbol{\pi}^\top
\boldsymbol{g}(\boldsymbol{x},\boldsymbol{y},x_0).
\end{equation}
By strong LP duality,
$z_L=\min_{(\boldsymbol{x},\boldsymbol{y},x_0)\in\mathcal{Q}}
\mathcal{L}_{\boldsymbol{\pi}}(\boldsymbol{x},\boldsymbol{y},x_0)$.
The following proposition decomposes the objective gap into
two nonnegative terms that we exploit for reduced-cost
propagation in CP.

\begin{proposition}\label{prop_lagrangian_gap}
For any feasible solution $(\boldsymbol{x},\boldsymbol{y},x_0)$
of~\eqref{eq_MIP_matrix}, we have
\begin{equation}\label{eq_lagrangian_gap}
\begin{aligned}
f(\boldsymbol{x},x_0)-z_L
={}&\bigl(f(\boldsymbol{x},x_0)
-\mathcal{L}_{\boldsymbol{\pi}}(\boldsymbol{x},\boldsymbol{y},x_0)\bigr) +\bigl(\mathcal{L}_{\boldsymbol{\pi}}(\boldsymbol{x},\boldsymbol{y},x_0)
-z_L\bigr),
\end{aligned}
\end{equation}
where both terms on the right-hand side are nonnegative.
\end{proposition}

\begin{proof}
By primal and dual feasibility,
$\boldsymbol{g}(\boldsymbol{x},\boldsymbol{y},x_0)
\geq\boldsymbol{0}$ and $\boldsymbol{\pi}\leq\boldsymbol{0}$.
Moreover, $(\boldsymbol{x},\boldsymbol{y},x_0)\in\mathcal{Q}$.
Thus,
$
f(\boldsymbol{x},x_0)\geq
\mathcal{L}_{\boldsymbol{\pi}}(\boldsymbol{x},\boldsymbol{y},x_0)
\geq z_L
$
and the result follows. \qed
\end{proof}

\subsection{Compact Arc-Flow-Based Cost Propagation}

We exploit the two terms in~\eqref{eq_lagrangian_gap} for reduced-cost propagation without maintaining the arc-flow network during CP search. The first term is given by $s:=f(\boldsymbol{x},x_0)
-\mathcal{L}_{\boldsymbol{\pi}}(\boldsymbol{x},\boldsymbol{y},x_0)
=-\boldsymbol{\pi}^\top
\boldsymbol{g}(\boldsymbol{x},\boldsymbol{y},x_0)$. To characterize the second term, we rewrite
\eqref{eq_lagrangian_full} as
\begin{equation}\label{eq_lagrangian_arc}
\mathcal{L}_{\boldsymbol{\pi}}(\boldsymbol{x},\boldsymbol{y},x_0)
=\boldsymbol{\pi}^\top\boldsymbol{b}
+\underbrace{(\boldsymbol{c}^\top-\boldsymbol{\pi}^\top\boldsymbol{A})}_{\bar{\boldsymbol{c}}^\top}\boldsymbol{x}
+\underbrace{(-\boldsymbol{\pi}^\top\boldsymbol{D})}_{\bar{\boldsymbol{d}}^\top}\boldsymbol{y}
+\underbrace{(c_0-\boldsymbol{a}_0^\top\boldsymbol{\pi})}_{\bar c_0}x_0.
\end{equation}

Since $x_0>0$ at any feasible LP solution for either objective, complementary slackness implies that its reduced cost $\bar c_0$ is zero. Exploiting the separability of $\mathcal{Q}$, we define the modified cost of each route $r\in\R$ as $\theta_r:=(\bar{\boldsymbol{c}}^r)^\top\boldsymbol{x}^r
+(\bar{\boldsymbol{d}}^r)^\top\boldsymbol{y}^r$ and its minimum value as $\theta_r^\star:=\min_{(\boldsymbol{x}^r,\boldsymbol{y}^r)
\in\mathcal{Q}^r}\theta_r$.  We can express the gap above the LP bound as follows.

\begin{proposition}\label{prop_cp_gap}
For any feasible solution $(\boldsymbol{x},\boldsymbol{y},x_0)$
of~\eqref{eq_MIP_matrix}, we have
\begin{equation}\label{eq_cp_gap}
f(\boldsymbol{x},x_0)-z_L
=s+\sum_{r\in\R}(\theta_r-\theta_r^\star),
\end{equation}
where all terms on the right-hand side are nonnegative.
\end{proposition}

\begin{proof}
Since $\bar c_0=0$, \eqref{eq_lagrangian_arc} gives
$\mathcal{L}_{\boldsymbol{\pi}}(\boldsymbol{x},\boldsymbol{y},x_0)
=\boldsymbol{\pi}^\top\boldsymbol{b}+\sum_{r\in\R}\theta_r$.
By strong duality and the separability of $\mathcal{Q}$, $z_L=\boldsymbol{\pi}^\top\boldsymbol{b}+\sum_{r\in\R}\theta_r^\star$. Thus, the second term in~\eqref{eq_lagrangian_gap} is $\mathcal{L}_{\boldsymbol{\pi}}(\boldsymbol{x},\boldsymbol{y},x_0)-z_L =\sum_{r\in\R}(\theta_r-\theta_r^\star)$, which yields~\eqref{eq_cp_gap}. Nonnegativity follows from primal and dual feasibility ($s\geq0$) and the definition of $\theta_r^\star$.
\qed
\end{proof}

Observe that $s$ and $\theta_r - \theta_r^\star$ represent aggregate LP reduced-cost contributions. Namely, the slack variables have reduced costs $- \boldsymbol{\pi}$, giving their contribution $s = - \boldsymbol{\pi}^{\top} \boldsymbol{g}$. After substituting $\boldsymbol{x}$ using~\eqref{eq_LP_linking}, let $\boldsymbol{\rho}^r$ denote optimal dual multipliers associated with~\eqref{eq_LP_flow} for the given $\boldsymbol{\pi}$. The reduced costs of the arc variables are given by $\boldsymbol{\xi}^r:=(\boldsymbol{T}^r)^\top\bar{\boldsymbol{c}}^r+\bar{\boldsymbol{d}}^r-(\boldsymbol{F}^r)^\top\boldsymbol{\rho}^r\geq\boldsymbol{0}$. By~\eqref{eq_LP_linking} and~\eqref{eq_LP_flow}, their aggregate contribution is $(\boldsymbol{\xi}^r)^\top\boldsymbol{y}^r=\theta_r-(\boldsymbol{\rho}^r)^\top\boldsymbol{f}^r=\theta_r-\theta_r^\star$,
where the last equality follows from complementary slackness at an optimal LP solution.

We use equation~\eqref{eq_cp_gap} to derive the associated cost-bounding constraint in CP. We first introduce $s$ and $\theta_r$ as CP variables. For cost minimization, their definitions can be expressed in terms of the existing CP variables as
\[
\begin{array}{l}
    s = - \boldsymbol{\pi}^{\top}
    \bigl( \boldsymbol{b} - \boldsymbol{A} \boldsymbol{x}
    - \boldsymbol{a}_0 x_0 \bigr)
    + \sum_{r \in \R} \pi_r^{\mathrm{adj}}
    \big(
        \sum_{k = 1}^{N + 1} \operatorname{presenceOf}(B_{rk}) - 1
    \big),\\[1ex]
    \theta_r = (\bar{\boldsymbol{c}}^r)^{\top} \boldsymbol{x}^r
    - \pi_r^{\mathrm{adj}}
    \big(
        \sum_{k = 1}^{N + 1} \operatorname{presenceOf}(B_{rk}) - 1
    \big), \quad \text{for each~} r \in \R,
\end{array}
\]
where $\boldsymbol{x}$ is given by~\eqref{eq_CP_linking}, and $\pi_r^{\mathrm{adj}}$ is the component of $\boldsymbol{\pi}$ associated with the power-adjustment constraint (MIP-h). These expressions follow directly from Proposition~\ref{prop_equivalence}.
For makespan minimization, the terminal-arc expressions $\sum_{t\in\T^r}\sum_{\ell=1}^L t\,y^r_{((t,w_\ell),d)}$ are replaced by $\operatorname{endOf}(I_r)$, yielding analogous expressions for $s$ and $\theta_r$.

We next impose the lower bounds $s \geq 0$ and $\theta_r \geq \theta_r^\star$ and add the aggregate cost-bounding constraint as
\begin{equation*}
    f(\boldsymbol{x}, x_0) \ge z_L + s
    + \sum_{r \in \R} (\theta_r - \theta_r^\star).
\end{equation*}
We refer to this as \emph{combined propagation}. 
By nonnegativity of the route and the slack reduced-cost contributions, we can also omit either one of these terms, together with their associated auxiliary variables and constraints, yielding \emph{slack-based propagation} and \emph{route-based propagation}, respectively. In all three variants, increasing the lower bounds on the contributions strengthens the objective lower bound. Conversely, an incumbent of value $\overline{z}$ limits these contributions to $\overline{z}-z_L$ for improving solutions, facilitating cost-based filtering.

\subsection{Embedded Arc-Flow-Based Cost Propagation}
\label{ss_network}

Alternatively, we can exploit reduced-cost information
directly in the arc-flow variable space through shortest-path
computations~\citep{demassey2006cost,bergman2015lagrangian}.
For each route $r\in\R$, we introduce binary arc variables
$\boldsymbol{y}^r$ into CP and impose
\eqref{eq_LP_linking}--\eqref{eq_LP_flow},
using~\eqref{eq_CP_linking} to express the charging variables.
For each vertex $i\in\V^r$, we also introduce forward and
backward shortest-path label variables $L_\rightarrow^r(i)$
and $L_\leftarrow^r(i)$ under reduced costs
$\boldsymbol{\xi}^r$.
Setting $L_\rightarrow^r(o)=L_\leftarrow^r(d)=0$, we impose, for $i\neq o$ and $i\neq d$, respectively,
\begin{equation*}
L_\rightarrow^r(i)
=\min_{\substack{a=(j,i)\in\A^r\\y_a^r=1}}
\{L_\rightarrow^r(j)+\xi_a^r\},
\quad
L_\leftarrow^r(i)
=\min_{\substack{a=(i,j)\in\A^r\\y_a^r=1}}
\{\xi_a^r+L_\leftarrow^r(j)\},
\end{equation*}
where the minimum over an empty set is $+\infty$.
These standard dynamic programming recursions can be modeled using conditional and minimum expressions.

For each route $r\in\R$, any feasible assignment to
$\boldsymbol{y}^r$ selects a single $o$--$d$ path.
As a result, $L_\rightarrow^r(d)$ represents the total
reduced cost of this path, i.e.,
$L_\rightarrow^r(d)=(\boldsymbol{\xi}^r)^\top
\boldsymbol{y}^r=\theta_r-\theta_r^\star$.
By~\eqref{eq_cp_gap} and the nonnegativity of $s$,
we can therefore impose
$f(\boldsymbol{x},x_0)\geq
z_L+\sum_{r\in\R}L_\rightarrow^r(d)$.
To facilitate arc-specific filtering, observe that if an arc
$a=(i,j)\in\A^r$ is selected, then
$L_\rightarrow^r(d)=L_\rightarrow^r(i)+\xi_a^r+L_\leftarrow^r(j)$.
Substituting this expression for the contribution of route
$r$ into the preceding inequality, we obtain
\begin{equation}\label{eq_network_arc}
y_a^r=1\implies f(\boldsymbol{x},x_0)\geq z_L
+\sum_{q\in\R\setminus\{r\}}L_\rightarrow^q(d)
+L_\rightarrow^r(i)+\xi_a^r+L_\leftarrow^r(j).
\end{equation}

As arcs are eliminated during CP search, the lower bounds on the shortest-path labels may increase, allowing~\eqref{eq_network_arc} to filter further arcs. While route-based propagation exploits aggregate path reduced costs, embedded propagation enables arc-specific filtering at the expense of maintaining the arc-flow network during search. Such filtering is typically performed through dedicated propagators, whereas our embedded approach relies on built-in CP propagators, similar to the approach by \citet{KatsirelosNW08,KatsirelosNW11}.

\section{Computational Study} \label{s_results}

We evaluate the computational performance of the different approaches in solving the E-VCSP-CGC. Section~\ref{ss_instances} describes the experimental setup. Section~\ref{s_arcFlow_CP} compares arc-flow MIP and standalone CP under fixed and adjustable charging power and assesses the impact of the valid inequalities and lower bounds from~\S\ref{ss_strengthening}. Section~\ref{ss_integration} evaluates the cost propagation strategies introduced in~\S\ref{s_integrated}. Finally, Section~\ref{ss_sensitivity} examines the sensitivity of the approaches to electricity tariffs.

\subsection{Experimental Setup} \label{ss_instances}

We adapt the benchmark of~\citet{yamin2026branchpricecut}, comprising 112 instances of overnight EV routing and charging scheduling on a capacitated grid with adjustable power. We construct charging scheduling instances by retaining the vehicles from each optimal routing solution. In the resulting instances, the number of EVs ranges from 3 to 16, the number of chargers from 2 to 7, the grid capacity from 10.8 to 64.8 kW, and the planning horizon from 23 to 145 periods, yielding a diverse testbed. 

The instances use $\tau=1/12$ hours (5 minutes), charging power levels $\W=\{3.59,7.19,10.79\}$ kW, and at most $N=3$ power adjustments per EV. All EVs are available for charging from the start of the planning horizon, i.e., $\underline{T}_r=1$ for all $r\in\R$. We divide the planning horizon into three roughly equal parts with baseline electricity tariffs of 1, 2, and 3, respectively, reflecting the lower overnight and higher daytime tariffs in practice~\citep{pelletier2018charge}. We set the FRD charge to $F=0.5\cdot\tau\cdot\overline{T}$. Since the original instances are designed to be highly congested, we scale the charging requirements to $\alpha\cdot Q_r$ for $\alpha\in\{1,0.85,0.70\}$, with smaller values of $\alpha$ reducing congestion at the charging station and increasing scheduling flexibility. This yields $112\cdot 3=336$ instances.

We implement all approaches in C++ using IBM CPLEX and CP Optimizer 22.1, with a relative optimality gap tolerance of $0.01\%$. Experiments are conducted on a Linux machine with an Intel Xeon Gold 6248R CPU at 3.00 GHz and 48 GB of RAM, using up to eight threads and a 300-second time limit. We incorporate the inequalities and lower bounds from \S\ref{ss_strengthening}. The code, instances, and results are available at \url{https://github.com/dyaminsilva/CP-for-EVCSP}.

\subsection{Performance of Arc-Flow MIP and CP} \label{s_arcFlow_CP}

We first investigate the impact of adjustable charging power on the performance of both formulations, as adjustable power is a key feature distinguishing EV charging scheduling from more traditional scheduling problems. We also assess the gains from the strengthening inequalities and lower bounds from \S\ref{ss_strengthening}.

\begin{figure}[tb]
\centering
\begingroup
\providecommand{\PowerDataDir}{power-strengthening/data}
\pgfplotsset{
  power/MIP/.style={color=MIPColor,mark=*},
  power/CP/.style={color=CPColor,mark=square*},
  power/solid/.style={solid},
  power/dashed/.style={dash pattern=on 4pt off 2pt},
  power/curve/.style={
    const plot,line width=.85pt,mark size=1.5pt,mark repeat=150,
    mark options={solid,fill=.,draw=.,line width=.5pt}
  }
}

% Arguments: panel filename, method, configuration style, marker phase.
\newcommand{\PowerCurve}[4]{%
  \addplot[power/curve,power/#2,power/#3,mark phase=#4]
    table[x=x,y=#2_#3] {\PowerDataDir/#1.dat};
}
\newcommand{\PowerPanel}[1]{%
  \PowerCurve{#1}{MIP}{solid}{7}
  \PowerCurve{#1}{MIP}{dashed}{17}
  \PowerCurve{#1}{CP}{solid}{27}
  \PowerCurve{#1}{CP}{dashed}{37}
}
\newcommand{\PowerAxisLabels}{%
  \node[anchor=north,font=\fontsize{7}{8}\selectfont]
    at (axis description cs:.25,-.32) {Time (s)};
  \node[anchor=north,font=\fontsize{7}{8}\selectfont]
    at (axis description cs:.785,-.32) {LB gap (\%)};
}
\newcommand{\PowerConfigLegend}[4]{%
  \begin{scope}[shift={(#1)}]
    \node[font=\fontsize{7.5}{8.5}\selectfont] at (0,9.5mm) {#2};
    \draw[line width=.85pt] (-17mm,5.5mm)--(-12mm,5.5mm);
    \node[anchor=west,font=\fontsize{7}{8}\selectfont]
      at (-11mm,5.5mm) {#3};
    \draw[line width=.85pt,dash pattern=on 4pt off 2pt]
      (2mm,5.5mm)--(7mm,5.5mm);
    \node[anchor=west,font=\fontsize{7}{8}\selectfont]
      at (8mm,5.5mm) {#4};
  \end{scope}
}

\begin{tikzpicture}
\begin{groupplot}[
  group style={group name=powerbounds,group size=2 by 2,
               horizontal sep=8mm,vertical sep=9mm},
  scale only axis,width=.405\textwidth,height=.125\textwidth,
  % The script already encodes both logarithmic regions; do not add xmode=log.
  xmin=0,xmax=1,ymin=0,
  axis x line*=bottom,axis y line*=left,
  axis line style={line width=.5pt},tick style={line width=.45pt},
  tick align=outside,major tick length=1.7pt,
  tick label style={font=\fontsize{6}{7}\selectfont},
  xtick={0,.223357810322,.5,.641666666667,.785,1},
  xticklabels={0.01,1,300,$10^{-3}$,$10^{-1}$,$10^2$},
  ymajorgrids=true,grid style={gray!25,line width=.35pt},clip=false
]
\nextgroupplot[ymax=257.715,ytick={0,83,166,249}]
\PowerPanel{power-makespan}
\nextgroupplot[ymax=347.76,ytick={0,112,224,336}]
\PowerPanel{strengthening-makespan}
\nextgroupplot[ymax=257.715,ytick={0,83,166,249}]
\PowerPanel{power-costs}
\PowerAxisLabels
\nextgroupplot[ymax=347.76,ytick={0,112,224,336}]
\PowerPanel{strengthening-costs}
\PowerAxisLabels
\end{groupplot}

% Draw after the axes are complete so every divider uses its own panel anchors.
\foreach \panel in {c1r1,c2r1,c1r2,c2r2}{
  \draw[black,line width=.65pt]
    (powerbounds \panel.south)--(powerbounds \panel.north);
}

% Row labels just above the top-left corners, clear of the curves.
\node[anchor=south west,font=\fontsize{7}{8}\selectfont\bfseries]
  at ([yshift=1pt]powerbounds c1r1.north west) {Makespan};
\node[anchor=south west,font=\fontsize{7}{8}\selectfont\bfseries]
  at ([yshift=1pt]powerbounds c1r2.north west) {Costs};

\PowerConfigLegend{powerbounds c1r1.north}
  {Fixed vs. adjustable power}{Fixed}{Adjustable}
\PowerConfigLegend{powerbounds c2r1.north}
  {With vs. without strengthening}{With}{Without}
\begin{scope}[shift={($(powerbounds c1r1.north)!0.5!(powerbounds c2r1.north)+(0,14mm)$)}]
  \draw[MIPColor,line width=.85pt] (-20mm,0)--(-15mm,0);
  \draw[MIPColor,fill=MIPColor,line width=.5pt] (-17.5mm,0) circle[radius=1.5pt];
  \node[anchor=west,font=\fontsize{7}{8}\selectfont] at (-14mm,0) {Arc-flow MIP};
  \draw[CPColor,line width=.85pt] (8mm,0)--(13mm,0);
  \draw[CPColor,fill=CPColor,line width=.5pt] (10mm,-.5mm) rectangle (11mm,.5mm);
  \node[anchor=west,font=\fontsize{7}{8}\selectfont] at (14mm,0) {CP};
\end{scope}
\node[rotate=90,font=\fontsize{7}{8}\selectfont]
  at ($(powerbounds c1r1.west)!0.5!(powerbounds c1r2.west)+(-8mm,0)$)
  {Number of instances};
\end{tikzpicture}
\endgroup
\caption{Fixed versus adjustable power (left, 249 instances)
and strengthening (right, 336 instances).
Top: makespan minimization; bottom: cost minimization.}
\label{f_power_streng}
\end{figure}
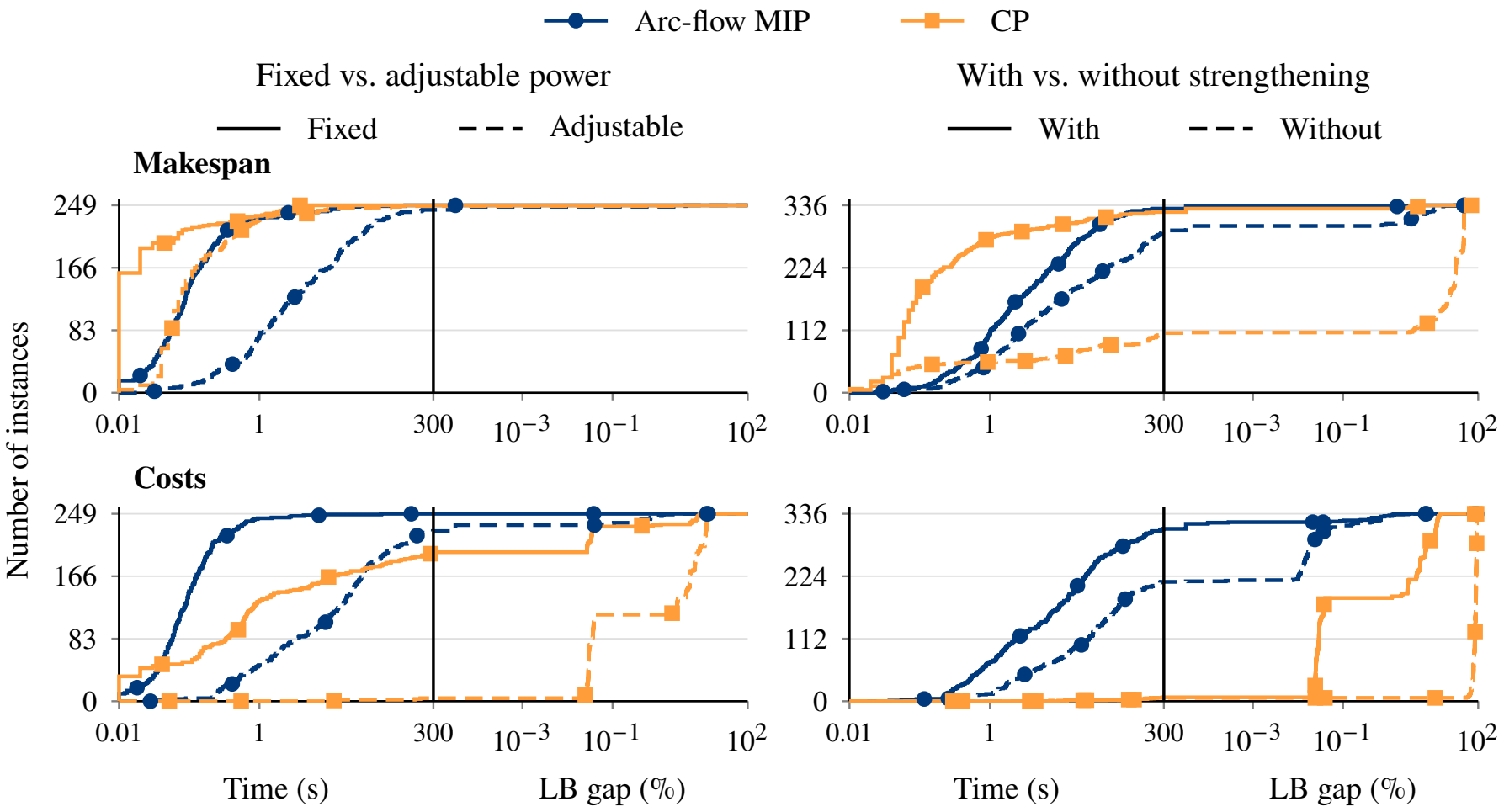

Figure~\ref{f_power_streng} compares fixed and adjustable power (left) and the formulations with and without strengthening (right), under both objectives. Under fixed power, EVs can charge only at the maximum power $w_L$. Since this restriction may render instances infeasible, we consider only the 249 instances feasible under fixed power, while the strengthening comparison includes all 336 instances with adjustable power. To the left of the vertical line (time limit), each plot shows the cumulative number of instances solved within a given running time; to the right, the cumulative number with a final lower (dual) bound (LB) gap not exceeding a given value. All gaps are computed relative to the best-known feasible objective value, using the costs of MIP makespan schedules for two instances for which no feasible solution was found under cost minimization. We focus on LB gaps because both approaches generally obtain tight upper (primal) bounds (UBs).

% In the paper preamble: \input{power-strengthening/preamble.tex}

Regarding fixed versus adjustable power, CP performs particularly well when minimizing makespan with fixed power, a setting that resembles traditional scheduling with constant resource consumption. Its advantage over arc-flow MIP becomes more pronounced with adjustable power, both in running times and in the number of instances solved. Under cost minimization, however, adjustable power makes the problem considerably more challenging, particularly for CP: the number of instances solved decreases from 198 to 4, compared with a decrease from 249 to 226 for arc-flow MIP.

As for strengthening, both formulations benefit significantly under makespan minimization, especially CP, which solves 324 instances instead of 107. Under cost minimization, strengthening also considerably improves the lower bounds of CP, as reflected in the LB gap distributions, yet the number of instances solved increases only from six to seven. Overall, with strengthening, CP is considerably faster than arc-flow MIP under makespan minimization but remains far from competitive under cost minimization.

\subsection{Assessment of Arc-Flow-Based Cost Propagation in CP}
\label{ss_integration}

In this set of experiments, we compare the compact combined slack- and route-based propagation (CP+SR) with embedded propagation (CP+E), as introduced in \S\ref{s_integrated}. We also include CP with only the initial arc-flow LP bound (CP+LP), imposed through $f(\boldsymbol{x},x_0)\geq z_L$, to isolate the gains from propagation beyond those of the initial bound. For all CP extensions, we solve the arc-flow LP relaxation once to recover the dual multipliers and objective value, including LP solution and bound-preparation times in the running times. We focus on cost minimization, where the weak performance of standalone CP leaves greater room for improvement through propagation.

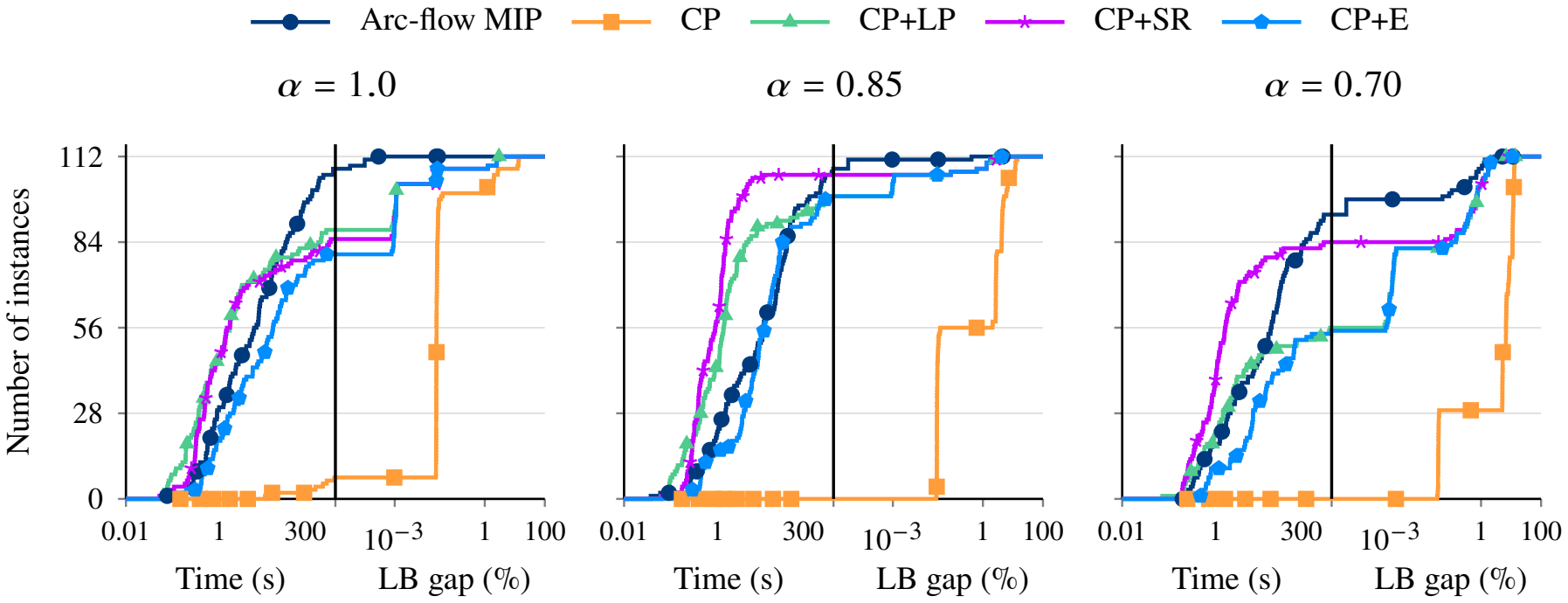
\begin{figure}[tb]
\centering
\begingroup
\providecommand{\IntegrationDataDir}{integration/data}
\pgfplotsset{
  integration/MIP/.style={color=MIPColor,solid,mark=*},
  integration/CP/.style={color=CPColor,solid,mark=square*},
  integration/CP-LP/.style={color=LPColor,solid,mark=triangle*},
  integration/CP-SR/.style={color=SRColor,solid,mark=star},
  integration/CP-E/.style={color=EColor,solid,mark=pentagon*},
  integration/curve/.style={const plot,line width=.85pt,
    mark size=1.5pt,mark repeat=50,
    mark options={solid,fill=.,draw=.,line width=.5pt}}
}
% Arguments: alpha (filename), method (column), marker phase.
\newcommand{\IntegrationCurve}[3]{%
  \addplot[integration/curve,integration/#2,mark phase=#3,forget plot]
    table[x=x,y=#2] {\IntegrationDataDir/alpha-#1.dat};
}
\newcommand{\IntegrationPanel}[1]{%
  \IntegrationCurve{#1}{MIP}{7}
  \IntegrationCurve{#1}{CP}{17}
  \IntegrationCurve{#1}{CP-LP}{27}
  \IntegrationCurve{#1}{CP-SR}{37}
  \IntegrationCurve{#1}{CP-E}{47}
  \node[anchor=north,font=\fontsize{7}{8}\selectfont]
    at (axis description cs:.25,-.15) {Time (s)};
  \node[anchor=north,font=\fontsize{7}{8}\selectfont]
    at (axis description cs:.785,-.15) {LB gap (\%)};
}
\begin{tikzpicture}
\begin{groupplot}[
  group style={group name=integrationbounds,group size=3 by 1,horizontal sep=6mm},
  scale only axis,width=.26\textwidth,height=.22\textwidth,
  % Data coordinates already encode the two log scales; do not add xmode=log.
  xmin=0,xmax=1,ymin=0,ymax=116,
  axis x line*=bottom,axis y line*=left,
  axis line style={line width=.5pt},tick style={line width=.45pt},
  tick align=outside,major tick length=1.7pt,
  tick label style={font=\fontsize{6}{7}\selectfont},
  xtick={0,.223357810322,.5,.641666666667,.856666666667,1},
  xticklabels={0.01,1,{\makebox[0pt][r]{300\hspace{2pt}}},$10^{-3}$,1,100},
  ytick={0,28,56,84,112},ymajorgrids=true,
  grid style={gray!25,line width=.35pt},clip=false,
  ylabel style={font=\fontsize{7}{8}\selectfont},
  title style={font=\fontsize{8}{9}\selectfont,yshift=1pt},
  legend style={draw=none,fill=none,font=\fontsize{7}{8}\selectfont,
    legend columns=5,column sep=4pt,at={(.5,1.25)},anchor=south},
  legend cell align=left
]
\nextgroupplot[title={$\alpha=1.0$},ylabel={Number of instances}]
\IntegrationPanel{1.0}
\nextgroupplot[title={$\alpha=0.85$},yticklabels={}]
\IntegrationPanel{0.85}
\addlegendimage{integration/curve,integration/MIP}\addlegendentry{Arc-flow MIP}
\addlegendimage{integration/curve,integration/CP}\addlegendentry{CP}
\addlegendimage{integration/curve,integration/CP-LP}\addlegendentry{CP+LP}
\addlegendimage{integration/curve,integration/CP-SR}\addlegendentry{CP+SR}
\addlegendimage{integration/curve,integration/CP-E}\addlegendentry{CP+E}
\nextgroupplot[title={$\alpha=0.70$},yticklabels={}]
\IntegrationPanel{0.7}
\end{groupplot}
\foreach \panel in {c1r1,c2r1,c3r1}{
  \draw[black,line width=.65pt]
    (integrationbounds \panel.south)--(integrationbounds \panel.north);
}
\end{tikzpicture}
\endgroup
\caption{Propagation strategies under cost minimization (112 instances per $\alpha$).}
\label{f_integration}
\end{figure}

Following the same conventions as Figure~\ref{f_power_streng}, Figure~\ref{f_integration} compares the approaches across congestion levels~$\alpha$. CP+LP substantially improves the performance of standalone CP, with particularly large reductions in LB gaps at lower congestion levels. This is expected given the strength of the arc-flow LP relaxation augmented with the valid inequalities for these instances. 
The compact combined approach (CP+SR) yields further gains, particularly at lower congestion levels ($\alpha=0.85$ and $\alpha=0.70$), solving more instances than CP+LP and arc-flow MIP over a wide range of running times, although arc-flow MIP solves more instances overall. In contrast, the embedded approach (CP+E) generally performs worse than CP+SR and provides no clear advantage over CP+LP. Overall, while standalone CP is far from competitive with arc-flow MIP under cost minimization, integrating arc-flow reduced-cost information into CP allows it to outperform arc-flow MIP on most instances.

% Global colors: MIPColor, CPColor, LPColor, SRColor, EColor (paper preamble).

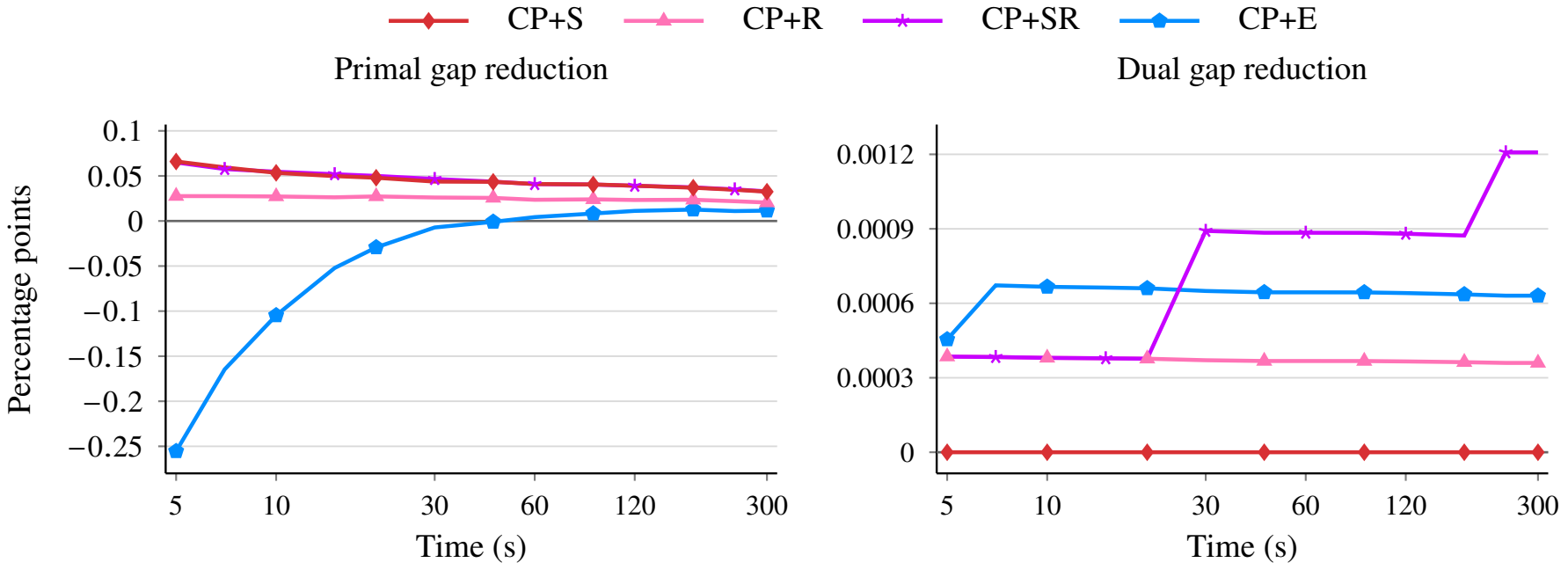
\begin{figure}[tb]
\centering
\begingroup
\def\SearchData{contributions/data/checkpoints.dat}
\pgfplotsset{
  search/S/.style={color=SColor,solid,mark=diamond*},
  search/R/.style={color=RColor,solid,mark=triangle*},
  search/SR/.style={color=SRColor,solid,mark=star},
  search/E/.style={color=EColor,solid,mark=pentagon*},
  search/curve/.style={line width=.85pt,mark size=1.5pt,
    mark options={solid,fill=.,draw=.,line width=.5pt}}
}

\newcommand{\SearchCurve}[3]{%
  \addplot[search/curve,search/#2,forget plot,#3]
    table[x=t,y=#1#2] {\SearchData};%
}

\newcommand{\SearchPanel}[1]{%
  \draw[black!60,line width=.5pt]
    (axis cs:4.65,0)--(axis cs:322,0);
  \SearchCurve{#1}{E}{mark=none}
  \SearchCurve{#1}{R}{mark=none}
  \SearchCurve{#1}{SR}{mark=none}
  \SearchCurve{#1}{S}{mark=none}
  \SearchCurve{#1}{E}{only marks,mark repeat=2,mark phase=1}
  \SearchCurve{#1}{R}{only marks,mark repeat=2,mark phase=1}
  \SearchCurve{#1}{S}{only marks,mark repeat=2,mark phase=1}
  \SearchCurve{#1}{SR}{only marks,mark repeat=2,mark phase=2}
}

\begin{tikzpicture}[font=\fontsize{7}{8}\selectfont]
\begin{groupplot}[
  group style={
    group name=timeline,
    group size=2 by 1,
    horizontal sep=12mm
  },
  scale only axis,
  width=.377\textwidth,
  height=.215\textwidth,
  xlabel={Time (s)},
  xlabel style={
    at={(axis description cs:.5,0)},
    anchor=north,
    yshift=-3.5mm,
    font=\fontsize{7}{8}\selectfont
  },
  xmode=log,
  xmin=4.65,xmax=322,
  xtick={5,10,30,60,120,300},
  xticklabels={5,10,30,60,120,300},
  minor x tick num=0,
  axis x line*=bottom,
  axis y line*=left,
  axis line style={line width=.45pt},
  tick align=outside,
  major tick length=1.6pt,
  tick style={line width=.4pt},
  tick label style={font=\fontsize{6}{7}\selectfont},
  title style={font=\fontsize{7}{8}\selectfont,yshift=-1pt},
  ymajorgrids=true,
  grid style={black!15,line width=.35pt},
  legend columns=4,
  legend cell align=left,
  legend style={
    at={(1.130,1.227)},
    anchor=south,
    draw=none,
    fill=none,
    font=\fontsize{7}{8}\selectfont,
    column sep=6pt,
    inner sep=0pt
  }
]

\nextgroupplot[
  title={Primal gap reduction},
  ylabel={Percentage points},
  ylabel style={font=\fontsize{7}{8}\selectfont},
  ymin=-.28,ymax=.107,
  ytick={-0.25,-0.2,-0.15,-0.1,-0.05,0,0.05,0.10},
  yticklabel style={
    /pgf/number format/fixed,
    /pgf/number format/precision=2
  }
]
\SearchPanel{U}

\addlegendimage{search/curve,search/S}
\addlegendentry{CP+S}
\addlegendimage{search/curve,search/R}
\addlegendentry{CP+R}
\addlegendimage{search/curve,search/SR}
\addlegendentry{CP+SR}
\addlegendimage{search/curve,search/E}
\addlegendentry{CP+E}

\nextgroupplot[
  title={Dual gap reduction},
  ymin=-.000085,ymax=.00132,
  scaled y ticks=false,
  ytick={0,.0003,.0006,.0009,.0012},
  yticklabels={0,0.0003,0.0006,0.0009,0.0012}
]
\SearchPanel{D}

\end{groupplot}
\end{tikzpicture}
\endgroup
\caption{Reductions in primal and dual gaps relative to CP+LP
under cost minimization.}
\label{f_contribution}
\end{figure}

To better understand the gains from propagation and isolate the contributions of slack- and route-based propagation, we also consider these two strategies individually (CP+S and CP+R, respectively). Figure~\ref{f_contribution} shows the evolution of primal and dual gap reductions relative to CP+LP for all four propagation strategies. At each checkpoint, we compute the shifted geometric means (shift $0.1\%$) of the latest confirmed UB and LB gaps over instances for which all five CP extensions have found feasible solutions by that time. We subtract the mean gap of each approach from that of CP+LP, with positive differences indicating improvements in percentage points. The number of instances considered increases from 295 at 5 seconds to 311 at 300 seconds.

The gains from propagation beyond those of the initial LP bound stem mainly from improvements in primal rather than dual bounds. This is consistent with the fact that the arc-flow LP relaxation already yields a very strong dual bound. CP+S yields larger primal gap reductions than CP+R, but only the latter improves dual bounds. Interestingly, CP+SR retains the primal gains of CP+S while achieving larger dual gap reductions than CP+R from 30 seconds onward, suggesting that the reduced-cost information associated with the slacks of the side constraints and that associated with individual charging paths complement each other and enable stronger propagation.

Although CP+R and CP+E initially exploit the same reduced-cost information, CP+E yields considerably worse primal bounds early in the search, likely due to its larger formulation. Across all 336 instances, CP+E has 16.2 times as many variables and 18.4 times as many constraints as CP+SR, based on shifted geometric means (shift 1). On the other hand, CP+E consistently achieves larger dual gap reductions than CP+S and CP+R, suggesting that arc-specific filtering through shortest-path labels can yield gains despite the overhead. However, CP+SR achieves even larger reductions from 30 seconds onward, presumably benefiting from more efficient built-in propagation in its smaller formulation. Together with Figure~\ref{f_integration}, these results indicate that, for the EV charging instances considered, compact propagation can improve both primal and dual bounds while outperforming embedded propagation, although a dedicated propagator could improve the performance of the latter.

\subsection{Sensitivity Analysis on Electricity Tariffs}
\label{ss_sensitivity}

We assess the sensitivity of the approaches to electricity tariffs. In addition to the baseline $(1,2,3)$, we consider flat $(2,2,2)$ and moderate $(1.5,2,2.5)$ tariffs, keeping the average tariff and FRD coefficient fixed. We fix $\alpha=0.85$ and focus on combined propagation (CP+SR). Table~\ref{t_sensitivity} reports the number of instances solved and the shifted geometric mean of running times (in seconds, shift 1) over all 112 instances per tariff profile.

\begin{table}[tb]
\centering
\caption{Sensitivity to electricity tariffs
($\alpha=0.85$; 112 instances per setting).}
\label{t_sensitivity}
\footnotesize
\setlength{\tabcolsep}{3pt}
\begin{adjustbox}{max width=0.55\textwidth,center}
\begin{tabular}{l*{6}{r}}
\toprule
& \multicolumn{2}{c}{$(2,2,2)$}
& \multicolumn{2}{c}{$(1.5,2,2.5)$}
& \multicolumn{2}{c}{$(1,2,3)$} \\
\cmidrule(lr){2-3}\cmidrule(lr){4-5}\cmidrule(lr){6-7}
Approach
& Solved & Time (s)
& Solved & Time (s)
& Solved & Time (s) \\
\midrule
Arc-flow MIP & 105 & 4.3 & 52 & 63.8 & 108 & 10.0 \\
\midrule
CP    & 102 & 1.6 & 0  & 300.0 & 0   & 300.1 \\
CP+LP & 102 & 1.7 & 30 & 82.1  & 99  & 4.0 \\
CP+SR & 102 & 1.6 & 37 & 58.6  & 106 & 1.5 \\
\bottomrule
\end{tabular}
\end{adjustbox}
\end{table}

Interestingly, standalone CP already performs well under flat tariffs. Moderate tariffs seem to be more challenging than baseline tariffs. Here, CP+SR solves 37 instances compared with 30 for CP+LP, reducing the mean running time from 82 to 59 seconds. Overall, cost-propagation gains persist under varying tariffs, with CP+SR achieving lower mean runtimes than arc-flow MIP but solving fewer instances.

\section{Conclusion} \label{s_conclusion}

We developed a CP formulation for EV charging scheduling with adjustable power and investigated how arc-flow reduced-cost information can enhance its performance without dedicated propagators. While standalone CP performs well under makespan minimization, it struggles under cost minimization with varying tariffs. Incorporating the arc-flow LP bound significantly improves its performance, with compact reduced-cost propagation yielding further gains, particularly in primal solution quality. For the instances considered, compact propagation outperforms embedded propagation. Future work could explore these propagation strategies in other applications and with different arc-flow representations, including those based on augmented or relaxed state spaces.

\paragraph{\textbf{AI Disclosure}}
We used OpenAI's ChatGPT and Codex to assist with language editing, presentation, code development, and debugging. We reviewed and verified the AI-assisted content and code and take full responsibility for their use.

\bibliographystyle{splncs04nat}
\bibliography{Bibliography}
\end{document}